\documentclass[12pt,leqno,oneside]{article}

\usepackage[T1]{fontenc}
\usepackage{lmodern}
\usepackage{amsmath,amssymb,amsthm,mathrsfs}
\usepackage{graphicx}
\usepackage{microtype}
\usepackage{xcolor}
\usepackage[colorlinks=true,linkcolor=blue,citecolor=blue,
            urlcolor=blue]{hyperref}

\usepackage[final,notref,notcite]{showkeys}

\numberwithin{equation}{section}

\newtheorem{Th}{Theorem}[section]
\newtheorem{Lemma}[Th]{Lemma}
\newtheorem{Cor}[Th]{Corollary}
\newtheorem{Prop}[Th]{Proposition}
{\theoremstyle{remark}\newtheorem{Exa}[Th]{Example}}
{\theoremstyle{remark}\newtheorem{Rem}[Th]{\bf Remark}}

\newcommand{\ZZ}{\mathbb{Z}}
\newcommand{\QQ}{\mathbb{Q}}
\newcommand{\CC}{\mathbb{C}}
\newcommand{\AAA}{\mathbb{A}}

\newcommand{\PP}{\mathbb{P}}
\newcommand{\FF}{\mathbb{F}}

\newcommand{\laa}{\langle}
\newcommand{\raa}{\rangle}
\newcommand{\ov}{\overline}
\newcommand{\wt}{\widetilde}

\newcommand{\ca}{\mathcal}
\newcommand{\bs}{\backslash}

\newcommand{\M}[4]{\left(\begin{array}{cc}
 #1 & #2\\
 #3 & #4
\end{array}\right)}
\newcommand{\Z}[1]{\ZZ/#1\ZZ}
\newcommand{\ii}{\mathrm{i}}
\newcommand{\trp}{^{\mathsf T}}

\DeclareMathOperator{\Tr}{Tr}
\DeclareMathOperator{\ord}{ord}
\DeclareMathOperator{\SL}{SL}
\DeclareMathOperator{\supp}{supp}

\newcommand{\sF}{\mathscr{F}}
\newcommand{\Qb}{\ov{\QQ}}
\newcommand{\F}{\ca F}
\newcommand{\de}{\delta}
\newcommand{\dd}{\mathrm d}
\newcommand{\dlog}{\dd\log}
\newcommand{\szero}{\scalebox{0.8}{$\scriptscriptstyle 0$}}
\newcommand{\gzerosubscript}[2]{\scalebox{0.8}{$#1#2$}}
\newcommand{\gzero}{g_{\mathpalette\gzerosubscript{0}}}
\newcommand{\Xg}{\mathscr S_{\gzero}}
\newcommand{\Rg}{\mathscr R_{\gzero}}

\hypersetup{
  pdfauthor={Hugo Chapdelaine},
  pdftitle={Single-shift rigidity for finite quantum dilogarithms}
}

\begin{document}
\title{\vspace{-1.6em}Single-shift rigidity for\\[3pt]
       finite quantum dilogarithms}
\author{Hugo Chapdelaine}
\date{December 2026}
\maketitle

\begin{abstract}
Radchenko and Wheeler recently proved the algebraicity of special
values of Faddeev's modular quantum dilogarithm associated with real
quadratic fields. In particular, this gives the algebraicity of the
Stark--Shintani ray class invariants occurring in the rank-one Stark
conjecture for these fields. In their construction, these special
values are indexed by elements of a finite abelian group $G$ written
additively. In this paper we address the question of how many of their
identities are needed to prove the algebraicity of the value at a
prescribed nonzero argument.

Let $E:G\longrightarrow\CC^\times$ with $E(0)=a$, where $a$ is
a fixed root of $a^2=1+\sqrt{|G|}\,a$. We show that for any fixed
$\gzero\ne0$ in $G$, the \emph{single row} of their Fourier identity,
obtained by fixing the shift parameter $v=-\gzero$ and letting
$u$ range over $G$, suffices to prove the algebraicity of both
$E(\gzero)$ and $E(-\gzero)$.
More precisely, as $E$ runs through the solutions of this row,
the pair $(E(\gzero),E(-\gzero))$ ranges over
a finite subset of $(\Qb^\times)^2$. There are at most $2^{|G|-1}$
possible values of $E(\gzero)$. For suitable groups $G$, the solutions
$E$ themselves form families of arbitrarily large dimension, obtained
by rescaling $E$ independently on the cosets of $\laa\gzero\raa$
other than $\laa\gzero\raa$ itself. Our proof proceeds by writing
down explicit algebraic equations for a shifted ratio function and
differentiating a symmetric quadratic form.
As an application, we give another proof of the algebraicity of the
values of finite quantum dilogarithms on arbitrary finite metric groups.
\end{abstract}

\addtolength{\abovedisplayskip}{-1pt}
\addtolength{\belowdisplayskip}{-1pt}

\section{One shift}

The starting point of this work is a question suggested by the recent
paper of Radchenko and Wheeler on the algebraicity of the
Stark--Shintani invariants \cite{RW}. They show that the special values
under consideration satisfy an overdetermined system of explicit
algebraic equations.
These special values give rise to what Radchenko and Wheeler call
{\it finite quantum dilogarithms}, namely functions on finite metric
groups satisfying a pentagon relation with a nonzero constant
term (see \cite[Definition~4 and Proposition~10]{RW}).
For groups of {\it odd order}, they prove that the
coordinates of $\Qb$-valued finite quantum dilogarithms are $2$-adic units.
They then use the constructibility of the coordinate projections
over $\Qb$ to show that each has finite image, thereby establishing
the algebraicity of the coordinates of every complex solution
\cite[Theorem~10 and Corollary~4]{RW}. Indeed, an infinite
constructible subset of the affine line over $\Qb$ is cofinite
and hence contains $2^{-k}$ for all sufficiently large $k$,
contradicting the $2$-adic unit condition.

For groups of {\it prime order}, Radchenko and Wheeler also give a proof
using Tao's uncertainty principle \cite[Theorem~9]{RW}. For the special
values arising from real quadratic fields (whose indexing groups
have rank at most two), their $2$-adic argument extends to even order
by means of additional distribution relations between different
groups \cite[Proposition~9 and Theorem~11]{RW}.
For {\it arbitrary finite quantum dilogarithms} on finite metric groups,
these additional distribution relations are not generally available.
To establish algebraicity without any restriction on the order or rank of
the group, Radchenko and Wheeler use fusion categories and Ocneanu
rigidity. Indeed, each finite quantum dilogarithm can be recovered
from its associated fusion category, up to relabelling the group
elements, and there are only finitely many equivalence classes of
such categories with prescribed fusion rules
\cite[Theorem~8 and \S\,5.5]{RW}.

In this paper we ask a more local question. In the notation of
Radchenko and Wheeler, let $G$ be the finite abelian group on which
$E=F_\gamma^+$ is defined, and fix a nonzero element
$\gzero\in G$. What can one deduce about
$E(\gzero)$ and $E(-\gzero)$ from a single row of their Fourier
identity \cite[(7)]{RW}? This row consists of the equations
obtained by fixing the second group variable $v=-\gzero$ in that
identity and letting the first group variable $u$ run through $G$.
As we shall see, once the normalization at the origin and nonvanishing
are given, these equations alone suffice to prove the algebraicity
of both values. This gives a direct passage from the identities of
\cite[Theorem~2]{RW} to the algebraicity assertion of
\cite[Theorem~1]{RW}.

For an arbitrary finite quantum dilogarithm $E$ on a finite metric
group $G$, the same Fourier rows follow from \cite[(36)]{RW}.
The normalization at the origin is a consequence of
\cite[Theorem~5]{RW} when $|G|>4$ and is part of the definition
under the convention of \cite[Remark~3]{RW} when $|G|\le4$.
Thus, by considering several rows,
we also obtain a proof of \cite[Theorem~8]{RW} which uses neither
$2$-adic bounds nor fusion categories (see Corollary~\ref{fqd}).

Fix an algebraic closure $\Qb$ of $\QQ$ inside $\CC$. Let $G$ be a
finite abelian group of order $N>1$, written additively, and let
$B:G\times G\longrightarrow\CC^\times$ be a {\it symmetric
bicharacter}, that is, a symmetric function which is multiplicative
in each variable. Notice that its values lie in the group
$\mu_N=\{\zeta\in\CC:\zeta^N=1\}$, since
$B(t,z)^N=B(Nt,z)=1$. Put $s=\sqrt N>0$ and let $a\in\Qb$ be either
root of
\begin{equation}\label{origin}
 a^2=1+sa .
\end{equation}
In particular, $a\ne0$ and $a^2\ne1$.

Let $\CC^G$ be the ring of all functions $f:G\rightarrow\CC$ and let
\begin{align}
 \sF(G)=\{f\in\CC^G\mid f(t)\ne0\text{ for all }t\in G\}
       =(\CC^\times)^G
\end{align}
be the multiplicative group of nonvanishing complex-valued
functions on $G$, with pointwise multiplication.

Given a function $E\in\sF(G)$ with $E(0)=a$, define
$E^*:G\longrightarrow\CC^\times$ by $E^*(0)=a^{-1}$ and $E^*(t)=E(t)$ for
$t\ne0$.
Thus the function $E^*$ is \emph{determined by $E$} and differs
from it only at $0$.

Let $\F$ denote the {\it normalized finite Fourier operator} associated
with $B$. For a function $f\in\CC^G$, it is defined by
\begin{align}\label{bird1}
 (\F f)(z)=\frac{1}{s}\sum_{t\in G}B(t,z)f(t)\qquad(z\in G).
\end{align}
We do not assume that $B$ is nondegenerate, since Fourier inversion
will not be needed.

Fix a nonzero element $\gzero\in G$ and put
\begin{align}\label{bird2}
 r_{\gzero}(t)=r_{\gzero,E}(t)=\frac{E(t)}{E^*(t-\gzero)}\qquad(t\in G).
\end{align}
We call $r_{\gzero}$ the \emph{shifted ratio function} associated
with $\gzero$, and refer to its values $r_{\gzero}(t)$ as the
\emph{ratios}.
Although $r_{\gzero,E}$ depends on the choice of $E$, we usually
write $r_{\gzero}$ when $E$ is clear from the context.
Note that the two values $E(\gzero)$ and $E(-\gzero)$ can be recovered
from the shifted ratio function since $r_{\gzero}(\gzero)=aE(\gzero)$
and $r_{\gzero}(0)=a/E(-\gzero)$, respectively.

By the \emph{row at $\gzero$} we mean the system of $N$ equations
\begin{equation}\label{row}
 (\F r_{\gzero})(z)=\frac{E(z-\gzero)}{E^*(z)E^*(-\gzero)}
                  \qquad(z\in G).
\end{equation}
It is useful to view \eqref{row} as a system in the $N-1$ variables
$E(t)$ for $t\in G\bs\{0\}$ (recall that the value $E(0)=a$ is
already prescribed). Note that once these $N-1$ values are specified,
the values of $E^*$ and $r_{\gzero}$ are completely determined.
The set of normalized solutions of this Fourier row is defined to be
\begin{align*}
 \Xg=\bigl\{E\in\sF(G)\mid E(0)=a\text{ and }E
                    \text{ satisfies }\eqref{row}\bigr\}.
\end{align*}

\begin{Th}[Single-shift rigidity]\label{one}
The set of pairs $\{(E(\gzero),E(-\gzero))\mid E\in\Xg\}$ is finite
and is contained in $(\Qb^\times)^2$.
\end{Th}

Here rigidity refers to the finiteness of the set of ordered pairs.
As we shall see, a single Fourier row can admit infinitely many
solutions $E$. One can also deduce a finiteness statement for the
functions themselves by considering several rows.

\begin{Cor}[Several rows]\label{several}
Let $S$ be a subset of $G\bs\{0\}$ such that
$S\cup(-S)=G\bs\{0\}$. There are only finitely many functions
$E\in\sF(G)$ with $E(0)=a$ satisfying the row at $g$ for every
$g\in S$, and all their values are algebraic. In particular, it
suffices to take one representative of each orbit of $g\mapsto-g$
on $G\bs\{0\}$.
\end{Cor}
\begin{proof}
For each $g\in S$, Theorem~\ref{one} gives only finitely many choices
for $(E(g),E(-g))$, all in $(\Qb^\times)^2$. These pairs and $E(0)=a$
determine $E$.
\end{proof}

Note that no parity or nonsquare hypothesis on $N$ is needed in
Theorem~\ref{one}. The proof has two ingredients. We first rewrite
the single Fourier row as an explicit system of polynomial equations
in the values of the shifted ratio function. We then differentiate a
symmetric quadratic form to obtain an irrational logarithmic relation,
which forces the two values to be constant on every irreducible
component of the resulting algebraic set.
We also give an explicit bound for the number of possible values
of $E(\gzero)$ in Proposition~\ref{bound}, by bounding the number
of irreducible components of a larger algebraic set obtained by
omitting the product equations.
In Section~\ref{poschar}, we give a second proof using orders of
vanishing, which also applies in sufficiently large positive
characteristic.

\section{The equations for the shifted ratio function}\label{ratios}

Since $\gzero\in G\bs\{0\}$ is fixed, we shall usually drop the index
from the shifted ratio function and write
\begin{align}\label{bird4}
 r=r_{\gzero}:G\longrightarrow\CC^\times.
\end{align}
For a given $E\in\Xg$, we put
\begin{align}\label{bird5}
 u_{\szero}=E(\gzero)=E^*(\gzero),\qquad
 v_{\szero}=E(-\gzero)=E^*(-\gzero),\qquad D=a^2-1=sa.
\end{align}
All three quantities are nonzero scalars.

\begin{samepage}
Note that for $t\in G\bs\{0,\gzero\}$ we have
$r(t)=E(t)/E^*(t-\gzero)=E(t)/E(t-\gzero)$. We call
\begin{align}\label{except}
 r(0)=\frac{a}{v_{\szero}},\qquad r(\gzero)=au_{\szero}
\end{align}
the two {\it exceptional ratios}. For $y\in G$, let $\de_y$ denote
the characteristic function of $\{y\}$.
\end{samepage}

Multiplying the $z$-th equation of \eqref{row} by $v_{\szero}r(z)$,
we find that
\begin{align}\label{product0}
 v_{\szero}r(z)(\F r)(z)
  &=\frac{E(z)}{E^*(z)}\,\frac{E(z-\gzero)}{E^*(z-\gzero)}\\
  &=1+D\bigl(\de_0(z)+\de_{\gzero}(z)\bigr)=:w_{\gzero}(z),
    \label{product}
\end{align}
where we recall that $D=a^2-1$ (see \eqref{bird5}).
Let us check \eqref{product}. The ratio $E(t)/E^*(t)$ is $a^2$ at
$t=0$ and $1$ if $t\ne0$. Thus the
right-hand side of \eqref{product0} is $a^2$ at the two distinct
positions $z=0$, $z=\gzero$ and $1$ elsewhere, which agrees with
the definition of $w_{\gzero}(z)$.

In particular, notice that after multiplication by $v_{\szero}r(z)$
the right-hand side of \eqref{product} no longer involves any of
the unknowns $E(t)$, $t\ne0$. If we sum \eqref{product} over
$z\in G$ we find
\begin{align}\label{frog1}
 v_{\szero}Q(r)=N+2D,
\end{align}
where
\begin{align}\label{bird6}
 Q(r)=\sum_{z\in G}r(z)(\F r)(z)
     =\frac{1}{s}\sum_{t,z\in G}B(t,z)r(t)r(z).
\end{align}
Here we view $Q:\CC^G\longrightarrow\CC$ as a quadratic form
evaluated at $r\in\sF(G)\subseteq\CC^G$.
The quadratic form $Q$ has a symmetric coefficient matrix because
$B$ is symmetric. Later in Section~\ref{proof} we shall differentiate
the quadratic form \eqref{bird6} in suitable algebraic coordinates.

We now reverse the point of view. For each $t\in G$, introduce an
indeterminate $X_t$, which will represent the value $r(t)$ of the
shifted ratio function given by \eqref{bird2}. Let
\begin{align}\label{cup1}
 J=\laa\gzero\raa\leq G
\end{align}
and let $A$ run through the cosets of $J$
in $G$. We consider the polynomial system
in the $N$ variables $X_t$, $t\in G$, given by
\begin{subequations}\label{ratiosystem}
\begin{align}
 \sum_{t\in G}X_t&=sa=D,\label{linear}\\
 X_z\sum_{t\in G}B(t,z)X_t
  &=\frac{s}{a}\,w_{\gzero}(z)X_0\qquad(z\ne0),\label{quadrics}\\
 \prod_{t\in A}X_t
  &=\begin{cases}
      a^2&\text{if }A=J,\\
      1&\text{if }A\ne J .
    \end{cases}\label{cycles}
\end{align}
\end{subequations}
We recall here that $w_{\gzero}\in \sF(G)$ was defined in \eqref{product}.
We call the affine system \eqref{ratiosystem} the
\emph{single-shift ratio system}. It consists of one linear
equation, $N-1$ quadratic equations and one product equation for
each coset. As we shall see, the product
equations in \eqref{cycles} are precisely the consistency conditions
for a tuple $(r(t))_{t\in G}$ to arise from a function $E\in\sF(G)$
with $E(0)=a$. In particular, they force every coordinate of a
solution to be nonzero.

Let
\begin{align}\label{cup2}
 K_0=\QQ\bigl(s,a,B(t,z)\mid t,z\in G\bigr)
\end{align}
be the coefficient field of the system \eqref{ratiosystem}.
It is a number field.
Let $\Rg$ be the algebraic set over $K_0$ defined by
\eqref{ratiosystem} in the affine space with coordinates $(X_t)_{t\in G}$.
For each field extension $k'/K_0$, its $k'$-points are thus given by
\begin{align}
 \Rg(k')=\bigl\{x\in(k')^G\mid x\text{ satisfies }\eqref{ratiosystem}\bigr\}
          \subseteq\bigl((k')^\times\bigr)^G .\label{ratioset}
\end{align}
We also write $X_t$ for the coordinate functions on $\Rg$. In
particular, at a point $x=(x_t)_{t\in G}\in\Rg(\CC)$, the value of
$X_t$ is given by $X_t(x)=x_t$.

By \eqref{cycles}, the product of the $X_t$ on each coset of $J$ is a
nonzero constant, so every $X_t$ is a unit in the coordinate ring of
$\Rg$. In particular, the functions
\begin{align}\label{frog3}
 U=\frac{X_{\gzero}}{a},\qquad V=\frac{a}{X_0}
\end{align}
are regular functions on $\Rg$.

The purpose of introducing $U$ and $V$ is to recover,
from the shifted ratio data, the pair of values appearing
in Theorem~\ref{one}. We thus consider the morphism
\begin{align*}
 f:\Rg\longrightarrow\AAA^2,\qquad x\longmapsto (U(x),V(x)).
\end{align*}

\begin{Prop}\label{dictionary}
The \emph{ratio map}
\begin{align}\label{ratiomap}
 \pi_{\gzero}:\Xg\longrightarrow\Rg(\CC),\qquad
 E\longmapsto x_E=(r_{\gzero,E}(t))_{t\in G}
\end{align}
is surjective, and
\begin{equation}\label{frog3b}
 f(\pi_{\gzero}(E))=(E(\gzero),E(-\gzero)).
\end{equation}
Moreover, for $E,E'\in\Xg$ we have
$\pi_{\gzero}(E)=\pi_{\gzero}(E')$ if and only if
there exists a function $\lambda:G/J\longrightarrow\CC^\times$
with $\lambda(J)=1$ such that
\begin{align*}
 E'(t)=\lambda(t+J)\cdot E(t)\qquad(t\in G).
\end{align*}
Recall here that $J=\laa\gzero\raa\leq G$ (see \eqref{cup1}).
\end{Prop}
\begin{proof}
Let $E\in\Xg$, and form its shifted ratio function $r=r_{\gzero,E}$.
We verify that the tuple $(r(t))_{t\in G}$ satisfies
\eqref{ratiosystem}, and hence defines a point of $\Rg(\CC)$.
Translation by $\gzero$ permutes every coset $A$ of $J$, so
\begin{align*}
 \prod_{t\in A} r(t)
 =\prod_{t\in A}\frac{E(t)}{E^*(t-\gzero)}
 =\prod_{t\in A}\frac{E(t)}{E^*(t)}.
\end{align*}
The right-hand side equals $a^2$ for $A=J$ and $1$ for the
other cosets, giving \eqref{cycles}. In particular, these product
equations follow directly from the \emph{definition of the ratios}
and the normalization $E(0)=a$,
without requiring knowledge of the individual values of $E$.

At $z=0$, equation \eqref{product}, together with
$v_{\szero}r(0)=a$ and $w_{\gzero}(0)=a^2$, gives
$(\F r)(0)=a$. Since $B(t,0)=1$, we obtain
\begin{align*}
 \sum_{t\in G}r(t)=s(\F r)(0)=sa=D.
\end{align*}
For $z\ne0$, substituting $v_{\szero}=a/r(0)$ into
\eqref{product} and expanding the Fourier transform gives
\begin{align*}
 r(z)\sum_{t\in G}B(t,z)r(t)
 =\frac{s}{a}\,w_{\gzero}(z)r(0).
\end{align*}
Upon putting $X_t=r(t)$, these are precisely
\eqref{linear} and \eqref{quadrics}, respectively. Thus
$x_E\in\Rg(\CC)$. Evaluating the functions $U$ and $V$ of
\eqref{frog3} at $x_E$, we obtain the following expressions in terms
of the two exceptional ratios in \eqref{except}:
\begin{align}\label{cup3}
 U(x_E)=\frac{r(\gzero)}{a}=E(\gzero),\qquad
 V(x_E)=\frac{a}{r(0)}=E(-\gzero),
\end{align}
as asserted in \eqref{frog3b}.

So far, we have thus shown that the ratio map $\pi_{\gzero}$ is well defined
and that evaluating $U$ and $V$ at $\pi_{\gzero}(E)$ recovers
the two values $E(\gzero)$ and $E(-\gzero)$.
It remains to prove that $\pi_{\gzero}$ is surjective and to
describe its fibres.

Take a point $x\in\Rg(\CC)$ and for each $t\in G$ define
$r(t)=X_t(x)$. We first use \eqref{cycles} to reconstruct a function
$E\in\sF(G)$ with $E(0)=a$ such that $r(t)=E(t)/E^*(t-\gzero)$.
Recall that $J=\laa \gzero\raa$ and put $m=|J|$. On $J$, set
$E(0)=a$ and define the other values successively by
\begin{align}
 E(\gzero)&=\frac{r(\gzero)}{a},\label{bird11}\\
 E(j\gzero)&=r(j\gzero)\cdot E((j-1)\gzero)\qquad(2\le j<m).
\end{align}
Since $-\gzero=(m-1)\gzero$, the recursion gives
$\prod_{j=1}^{m-1}r(j\gzero)=aE(-\gzero)$.
This also holds when $m=2$, in which case only \eqref{bird11} is
needed. The product condition on $J$ in \eqref{cycles} yields
\begin{align*}
 r(0)aE(-\gzero)=\prod_{t\in J}r(t)=a^2,\qquad
 r(0)=\frac{a}{E(-\gzero)}.
\end{align*}

Now let $A=t_A+J\in G/J$ be a coset different from $J$. Choose the value
$E(t_A)\in\CC^\times$ {\it arbitrarily} and define
the other values of $E$ successively by
\begin{align}\label{bird12}
 E(t_A+j\gzero)=r(t_A+j\gzero)\cdot E(t_A+(j-1)\gzero)
               \qquad(1\le j<m).
\end{align}
By construction, the values of $E$ defined in this way satisfy
\begin{align*}
 r(t_A+j\gzero)=
 \frac{E(t_A+j\gzero)}{E(t_A+(j-1)\gzero)}
 \qquad(1\le j<m).
\end{align*}
Multiplying these successive ratios we get a telescoping
product and find that
\begin{align*}
 \prod_{j=1}^{m-1}r(t_A+j\gzero)=\frac{E(t_A-\gzero)}{E(t_A)}.
\end{align*}
The product condition $\prod_{t\in A}r(t)=1$ in \eqref{cycles}
then gives $r(t_A)=E(t_A)/E(t_A-\gzero)$. Thus $r$ agrees with the
shifted ratio function $r_{\gzero,E}$ associated to the reconstructed
function $E\in\sF(G)$.

To complete the proof of the surjectivity of $\pi_{\gzero}$,
it remains to show that the reconstructed function $E$ belongs
to $\Xg$, that is, that it satisfies the Fourier row \eqref{row}.
Put $v_{\szero}=E^*(-\gzero)=E(-\gzero)$, so that
$v_{\szero}r(0)=a$ by construction. We first verify that
\begin{align}\label{frog4}
 v_{\szero}r(z)(\F r)(z)=w_{\gzero}(z)
 \qquad(z\in G).
\end{align}
Indeed, at $z=0$, equation \eqref{linear} gives
$(\F r)(0)=a$, and hence
\begin{align*}
 v_{\szero}r(0)(\F r)(0)=a^2=w_{\gzero}(0).
\end{align*}
For $z\ne0$, equation \eqref{quadrics} and the definition
of $\F$ give
\begin{align*}
 v_{\szero}r(z)(\F r)(z)
 =\frac{v_{\szero}r(0)}{a}w_{\gzero}(z)
 =w_{\gzero}(z).
\end{align*}
Using \eqref{frog4} and the definitions of $r$ and
$w_{\gzero}$,
we find that
\begin{align*}
 (\F r)(z)
  &=\frac{w_{\gzero}(z)}{v_{\szero}r(z)}\\
  &=\frac{1}{v_{\szero}}\,
    \frac{E(z)}{E^*(z)}\,\frac{E(z-\gzero)}{E^*(z-\gzero)}\,
    \frac{E^*(z-\gzero)}{E(z)}
    =\frac{E(z-\gzero)}{E^*(z)E^*(-\gzero)}.
\end{align*}
This is precisely \eqref{row}.

\smallskip\noindent
\emph{Freedom in reconstructing $E$ and description of the fibres.}
Fix a point $x=(r(t))_{t\in G}$ of $\Rg(\CC)$ and choose
$E\in\pi_{\gzero}^{-1}(x)$, which exists by surjectivity.
We now describe the freedom in reconstructing $E$ from its ratios,
or equivalently, the fibres of $\pi_{\gzero}$.

On $J$ the function $E$ is uniquely determined by its ratios
and by $E(0)=a$. On any other coset $A=t_A+J$,
\eqref{bird12} shows that every $E'\in\pi_{\gzero}^{-1}(x)$
satisfies
\begin{align*}
 E'(t)=\lambda(A)\cdot E(t)\qquad(t\in A),
\end{align*}
where $\lambda(A)=E'(t_A)/E(t_A)$.

Conversely, let $\lambda:G/J\longrightarrow\CC^\times$ be any
function satisfying $\lambda(J)=1$, and define
\begin{align*}
 E_\lambda(t)=\lambda(t+J)\cdot E(t)\qquad(t\in G).
\end{align*}
Since $t$ and $t-\gzero$ belong to the same coset of $J$,
this rescaling leaves every ratio $r(t)$ unchanged.
It also preserves the Fourier row \eqref{row}, since the numerator
$E(z-\gzero)$ and the factor $E^*(z)$ in the denominator are multiplied
by the same constant, while $E^*(-\gzero)$ remains unchanged.
Consequently,
\begin{align*}
 \pi_{\gzero}^{-1}(x)
 =\{E_\lambda:\lambda:G/J\longrightarrow\CC^\times,\
                  \lambda(J)=1\}.
\end{align*}
Thus the fibres of $\pi_{\gzero}$ describe precisely the freedom
in reconstructing $E$ from its ratios, completing the proof
of Proposition~\ref{dictionary}.
\end{proof}

Thus, for each fixed solution of \eqref{ratiosystem}, the corresponding
functions $E$ form a family parametrized by the torus
$(\CC^\times)^{[G:J]-1}$.
In particular, when $J\ne G$, each solution of the single Fourier row
belongs to a positive-dimensional family on which all the ratios are
fixed. These rescalings fix $E(\gzero)$ and $E(-\gzero)$, since both
of their arguments belong to $J=\laa \gzero\raa$.

\begin{Rem}[Degenerate bicharacters]
If $\Xg$ is nonempty, the radical of the symmetric bicharacter
$B$ is contained in $J$.
Indeed, let $E\in\Xg$ with shifted ratio function $r$, and let
$h\in G$ satisfy $B(t,h)=1$ for all $t\in G$.
Then $(\F r)(z+h)=(\F r)(z)$ for every $z\in G$, and therefore the function
\begin{align*}
 \kappa(z)=\frac{r(z)}{w_{\gzero}(z)}
     =\frac{1}{v_{\szero}(\F r)(z)}
\end{align*}
is invariant under translation by $h$.
By \eqref{cycles} and the definition of $w_{\gzero}$, we have
\begin{align*}
 \prod_{z\in A}\kappa(z)=
 \begin{cases}
   a^2/a^4=a^{-2}&\text{if }A=J,\\
   1&\text{if }A\ne J .
 \end{cases}
\end{align*}
Since $\kappa(z+h)=\kappa(z)$ for every $z\in G$, we have
\begin{align*}
 \prod_{z\in J+h}\kappa(z)=\prod_{z\in J}\kappa(z)=a^{-2}.
\end{align*}
As $a^2\ne1$, we must have $J+h=J$, and hence $h\in J$.

In fact, if $B$ is trivial, then $\Xg=\emptyset$. Indeed, suppose
that $B$ is trivial and $E\in\Xg$. Then $(\F r)(z)=(\F r)(0)=a$ for
every $z\in G$ by \eqref{linear}. Putting $\eta=a v_{\szero}$, we
have $r(z)=w_{\gzero}(z)/\eta$ by \eqref{product}. Taking the sum
and the product of the ratios and using \eqref{linear} and
\eqref{cycles}, we find
\begin{align*}
 \eta=\frac{N+2D}{D}=3-a^{-2},\qquad \eta^N=a^2.
\end{align*}
Since $a^2+a^{-2}=N+2$ and $a^2$ is irrational
(see Section~\ref{proof}), the conjugate of $a^2$ is $a^{-2}$.
Taking norms from $\QQ(a^2)$ to $\QQ$ in the equality $\eta^N=a^2$
gives
\begin{align*}
 1=\bigl((3-a^{-2})(3-a^2)\bigr)^N=(4-3N)^N,
\end{align*}
which is impossible for $N>1$.
\end{Rem}

It remains to show that, as the ratio tuple ranges over $\Rg(\CC)$,
only finitely many pairs can occur and that both coordinates are
algebraic. If $\Rg(\CC)$ is finite, this follows at once, since
$\Rg$ is defined over a number field. We do not settle in this paper the
question of whether $\Rg(\CC)$ is always finite.
When $N$ is prime and $B$ is nondegenerate, even the larger set
$Z(\CC)$ introduced in Section~\ref{proof} is finite
(see Remark~\ref{primeorder}).
As we shall see, the proof presented below requires no information
about the dimension of $\Rg$.

\section{Why the pair
  \texorpdfstring{$(E(\gzero),E(-\gzero))$}{(E(g0),E(-g0))}
  is algebraic}\label{proof}

We first derive the differential identity at the heart of the
argument. Put $k=\Qb$, and let $Y$ be an irreducible component of
the base change of $\Rg$ in \eqref{ratioset} from $K_0$ to $k$.
We work in its function field $k(Y)$ and use $X_t,U,V$ also for the
restrictions of these functions to $Y$. They are all units in the
coordinate ring of $Y$. We will use K\"ahler differentials of $k(Y)$ over
$k$ and write $\dlog u=\dd u/u$.

\smallskip\noindent
\emph{The differential of the sum.}
View $X=(X_t)_{t\in G}$ as a column vector and write
$\F=\frac1s(B(t,z))_{t,z\in G}$ also for the matrix of
the Fourier operator. The quadratic form defined in \eqref{bird6}
can then be written as
\begin{align}\label{frog5}
 Q(X)=X\trp\F X=\frac{1}{s}\sum_{t,z\in G}B(t,z)X_tX_z .
\end{align}
Here $\mathsf T$ denotes the ordinary transpose.
Since $VX_0=a$, multiplying \eqref{quadrics} by $V/s$
gives
\begin{align*}
 VX_z(\F X)(z)
 =\frac{V}{a}\,w_{\gzero}(z)X_0
 =w_{\gzero}(z)
 \qquad(z\ne0).
\end{align*}
Here $(\F X)(z)$ denotes the $z$-th coordinate of the
column vector $\F X$.
At $z=0$, \eqref{linear} gives $(\F X)(0)=a$, and hence
$VX_0(\F X)(0)=a^2=w_{\gzero}(0)$.
We have therefore established
\begin{align}\label{frog6}
 VX_z(\F X)(z)=w_{\gzero}(z)\qquad(z\in G).
\end{align}
Now summing \eqref{frog6} over $z\in G$ gives
\begin{align}\label{frog7}
 VQ(X)=N+2D.
\end{align}

The symmetry of $B$ implies $\F\trp=\F$, and hence
\begin{align}\label{frog7b}
 \dd(VQ(X))=Q(X)\,\dd V+2V\sum_{z\in G}(\F X)(z)\,\dd X_z .
\end{align}
The left-hand side of \eqref{frog7b} vanishes by \eqref{frog7}.
Using \eqref{frog6} and \eqref{frog7}, we find that
\begin{align}
 0&=(N+2D)\frac{\dd V}{V}
    +2\sum_{z\in G}w_{\gzero}(z)\frac{\dd X_z}{X_z}\notag\\
  &=(N+2D)\dlog V
    +2\,\dlog\!\left(\prod_{z\in G}X_z\right)
    +2D\bigl(\dlog X_0+\dlog X_{\gzero}\bigr),\label{frog8}
\end{align}
where the last equality follows from the definition of $w_{\gzero}$
in \eqref{product}. By \eqref{frog3} we have
$\dlog X_0=-\dlog V$ and $\dlog X_{\gzero}=\dlog U$.
Moreover, multiplying the equations in \eqref{cycles} gives
$\prod_{z\in G}X_z=a^2$ and therefore
$\dlog\!\left(\prod_{z\in G}X_z\right)=0$. Thus \eqref{frog8} reduces to
$N\,\dlog V+2D\,\dlog U=0$, or equivalently
\begin{align}\label{bird9}
 0=\dlog V-\rho\,\dlog U,\qquad\text{where }\rho=-\frac{2D}{N}.
\end{align}

\smallskip\noindent
\emph{The irrational slope.}
Since $D=sa$ and $a^2-sa=1$ by \eqref{origin}, we have
\begin{align*}
 (2D-N)^2=N^2+4N(a^2-sa)=N(N+4).
\end{align*}
Also, for every integer $N>1$ we have
\begin{align*}
 (N+1)^2<N(N+4)<(N+2)^2.
\end{align*}
Thus $N(N+4)$ lies strictly between two consecutive perfect squares.
It follows that $2D-N$, and hence $\rho=-2D/N$,
is irrational, regardless of whether $N$ itself is a perfect square.
\begin{Rem}
If we interpret \eqref{bird9} as an identity of ordinary analytic
differentials, then the functions $U=e^t$ and $V=e^{\rho t}$ give
a nonconstant solution.
\end{Rem}
For algebraic functions, the orders of zeros and poles are integers.
The following lemma uses this integrality to deduce constancy from
\eqref{bird9}. It is a special case of the general criterion in
\cite[Proposition~4]{Rosenlicht}.

\begin{Lemma}[Irrational logarithmic dependence]\label{irrlog}
Let $k$ be an algebraically closed field of characteristic zero
and let $K/k$ be a finitely generated field extension. Suppose
$U,V\in K^\times$ satisfy
\begin{align*}
 \dlog V=\rho\,\dlog U\quad\text{in }\Omega_{K/k}^1
\end{align*}
for some $\rho\in k\bs\QQ$. Then $U,V\in k^\times$.
\end{Lemma}
\begin{proof}
Suppose that $U$ is transcendental over $k$. Complete $U$ to a
transcendence basis of $K/k$, and let $k'$ be the field generated
over $k$ by the other members of the transcendence basis. The extension
$K/k'(U)$ is thus finite and separable.

Let $\partial=\dd/\dd U$ be the $k'$-linear derivation on
$k'(U)$ satisfying $\partial U=1$. By separability, $\partial$
extends uniquely to a derivation $\wt{\partial}$ on $K$.
By the universal property of K\"ahler differentials, the
$k$-linear derivation $\wt{\partial}$ induces a unique
$K$-linear map
\begin{align*}
 \Omega_{K/k}^1\longrightarrow K,\qquad
 \dd x\longmapsto\wt{\partial}x.
\end{align*}
Applying this map to the relation $\dlog V=\rho\,\dlog U$,
we find that
\begin{align*}
 \frac{\wt{\partial}V}{V}
 =\rho\frac{\wt{\partial}U}{U}
 =\frac{\rho}{U}.
\end{align*}
Put $n=[K:k'(U)]$ and
$W=\mathrm N_{K/k'(U)}(V)\in k'(U)^\times$.
Logarithmic differentiation of the norm gives
\begin{align}\label{fak}
 \frac{\partial W}{W}
 &=\Tr_{K/k'(U)}
   \left(\frac{\wt{\partial}V}{V}\right)
 =\Tr_{K/k'(U)}\left(\frac{\rho}{U}\right)
 =\frac{n\rho}{U}.
\end{align}
To justify the first equality in \eqref{fak}, let $\ov{\partial}$
denote the unique extension of $\partial$ to an algebraic closure
of $k'(U)$ containing $K$. By uniqueness, we have
$\ov{\partial}\circ\sigma=\sigma\circ\wt{\partial}$ for each
$k'(U)$-embedding $\sigma$ of $K$ into this algebraic closure.
The equality then follows by logarithmically differentiating
the product of the images of $V$ under these embeddings.

At the place $U=0$ of $k'(U)$, write $W=U^m h(U)$, where
$m=\ord_{U=0}W\in\ZZ$. Multiplying \eqref{fak} by $U$, we find that
\begin{align*}
 n\rho=U\frac{\partial W}{W}=m+U\frac{\partial h}{h}.
\end{align*}
Since $h$ is regular and nonzero at $U=0$, evaluating at $U=0$
gives $m=n\rho$, contrary to the irrationality of $\rho$.
We must therefore conclude that $U\in k$. If $V$ were transcendental
over $k$, the same argument, with $U,V$ interchanged and $\rho$
replaced by $1/\rho$, would give a contradiction. Hence $V\in k$
as well.
\end{proof}

We are now ready to prove the main theorem of this paper.
\begin{proof}[Proof of Theorem~\ref{one}]
With $k=\Qb$, the logarithmic relation \eqref{bird9} and the
irrationality of $\rho$ allow us to apply Lemma~\ref{irrlog} to
$U,V\in k(Y)^\times$. The lemma gives $U,V\in k^\times=\Qb^\times$
on each irreducible component $Y$ of $\Rg/k$.
Since the coordinate ring $k[Y]$ is contained in $k(Y)$,
these two regular functions are constant on $Y$, with
algebraic values. These equalities remain valid after
extension of scalars to $\CC$. Since $\Rg$ has only finitely
many irreducible components over $k$, the image $f(\Rg(\CC))$
is finite and contained in $(\Qb^\times)^2$.
By Proposition~\ref{dictionary}, this image is precisely
the set of attainable pairs.
\end{proof}

\begin{Rem}
Let $S,T$ be coordinates on $\AAA^2$. The equations
\eqref{ratiosystem} together with
\begin{equation}\label{coordinates}
 X_{\gzero}=aS,\qquad TX_0=a
\end{equation}
define the graph of $f$. Let $I$ be the ideal they generate in
$K_0[\{X_t\}_{t\in G},S,T]$. The ideal
$I\cap K_0[S,T]$ is called the {\it elimination ideal}
obtained by eliminating the variables $X_t$, $t\in G$.
In principle, this ideal can be computed using
a Gr\"obner basis with an elimination ordering.
Such a basis remains a Gr\"obner basis over $\CC$, so the closure
theorem \cite[Ch.~3, \S\,2]{CLO} identifies the complex zero set
of this ideal with the Zariski closure of $f(\Rg(\CC))$.
By Theorem~\ref{one},
this image is finite and hence already closed. Applying the same
argument to each coordinate separately, we also see that
\begin{align*}
 I\cap K_0[S]\ne(0)\qquad\text{and}\qquad I\cap K_0[T]\ne(0).
\end{align*}
\end{Rem}

\subsection*{The role of the product equations}

Which of the equations in \eqref{ratiosystem} did we use?
Let $Z$ be the algebraic set over the coefficient field $K_0$
defined in \eqref{cup2}, given by \eqref{linear}
and \eqref{quadrics} in the {\it algebraic torus}
with coordinates $X_t$, $t\in G$.
Thus we omit \emph{all} the product equations \eqref{cycles},
keeping the condition that the coordinates be nonzero.
We continue to write $U,V$ for the functions defined by
\eqref{frog3} and put $P=\prod_{t\in G}X_t$.

\begin{Prop}\label{bound}
On $Z(\CC)$ the function $U$ takes at most $2^{N-1}$ values, all
algebraic. On imposing the single equation $P=a^2$, the pair $(U,V)$
takes at most $N\,2^{N-1}$ values, all in $(\Qb^\times)^2$.
In particular, for each $E\in\Xg$ we have
\begin{align*}
 [K_0(E(\gzero)):K_0]\le 2^{N-1},\qquad
 [K_0(E(\gzero),E(-\gzero)):K_0]\le N\,2^{N-1}.
\end{align*}
\end{Prop}
\begin{proof}
Put $k=\Qb$. In the function field of any irreducible
component of $Z$ over $k$, the calculation up to
\eqref{frog8} still applies. Substituting
$X_0=a/V$ and $X_{\gzero}=aU$ in that identity gives
\begin{align*}
 0=N\,\dlog V+2\,\dlog P+2D\,\dlog U,
\end{align*}
or equivalently
\begin{align}\label{freeprod}
 \dlog(P^2V^N)=-2D\,\dlog U.
\end{align}
Since $-2D$ is irrational, Lemma~\ref{irrlog} shows that $U$ and
$P^2V^N$ are constant on each such component, with values in
$k^\times$. On imposing $P=a^2$, the value of $V^N$ is prescribed
on each component, so there are at most $N$ choices for $V$ there,
all algebraic.

Let $b_Z$ be the number of irreducible components of $Z$ over $k$.
To bound $b_Z$, start with the hyperplane \eqref{linear}, which has
degree one, and intersect successively with the $N-1$ quadrics
\eqref{quadrics}. Here the degree of a closed algebraic set is the sum
of the degrees of all its irreducible components, including those of
lower dimension. By the affine B\'ezout inequality
\cite[Remark~2(1) and Theorem~1]{Heintz}, this sum at most doubles
at each step. Each component has degree at least one, and passing to
the open set where all $X_t$ are nonzero cannot increase the number
of components. Thus $b_Z\le 2^{N-1}$.

It follows that $U$ takes at most $b_Z$ values on $Z(\CC)$ and that
$(U,V)$ takes at most $Nb_Z$ values on imposing $P=a^2$. Both sets
of values are already obtained on $k$-points. Indeed, by the
Nullstellensatz, each nonempty fibre over an algebraic value or pair
has a $k$-point. Both sets are therefore stable under conjugation
over $K_0$, since $Z$, $U$, $V$ and the equation $P=a^2$ are
defined over $K_0$. By Proposition~\ref{dictionary}, each $E\in\Xg$
gives such a pair.
Since $K_0$ is a number field, it is perfect. Hence the degree
$[K_0(E(\gzero),E(-\gzero)):K_0]$ equals the number of
distinct ordered pairs
\begin{align*}
 (\sigma(E(\gzero)),\sigma(E(-\gzero))),
 \qquad \sigma\in\operatorname{Gal}(\Qb/K_0).
\end{align*}
All these pairs belong to the finite set described above,
which proves the second degree bound. The first follows
similarly by counting the distinct conjugates of $E(\gzero)$.
\end{proof}

Thus, to prove that $U$ takes only finitely many values, {\it we did
not use any of the product equations \eqref{cycles}}. For the pair
$(U,V)$, we used only their product $P=a^2$.
Example~\ref{vary} shows that without this last condition $V$ can
take every value in $\CC^\times$.

\begin{Rem}\label{primeorder}
When $N=p$ is prime and $B$ is nondegenerate, $Z(\CC)$ itself is
finite. Indeed, following the argument of \cite[Theorem~9]{RW},
consider the projective closure $\ov Z$ of $Z$ in $\PP^p$,
with homogeneous coordinates $[\{X_t\}_{t\in G}:T]\in\PP^p$.
The hyperplane $H_\infty$ defined by $T=0$ is called the
{\it hyperplane at infinity}. Homogenizing \eqref{linear} and
\eqref{quadrics}, we see that every point of $\ov Z$ satisfies
\begin{align*}
 \sum_{t\in G}X_t=saT,\qquad
 X_z(\F X)(z)=\frac{1}{a}w_{\gzero}(z)X_0T
 \qquad(z\ne0).
\end{align*}
Thus a point of $\ov Z\cap H_\infty$ would give a nonzero
vector $X$ satisfying
\begin{align*}
 (\F X)(0)=0,\qquad
 X_z(\F X)(z)=0\qquad(z\ne0).
\end{align*}
It follows that $X_z(\F X)(z)=0$ for every $z\in G$.
In other words, whenever $X_z\ne0$, we have $(\F X)(z)=0$.
The supports of $X$ and $\F X$ would therefore be disjoint,
and hence
\begin{align*}
 |\supp X|+|\supp(\F X)|\le p,
\end{align*}
contrary to Tao's uncertainty principle \cite[Theorem~1.1]{Tao},
which states that
\begin{align*}
 |\supp X|+|\supp(\F X)|\ge p+1.
\end{align*}
Here $\F$ is the discrete Fourier transform up to normalization
and a permutation of the frequencies.

We have thus shown that $\ov Z\cap H_\infty=\varnothing$.
Since every positive-dimensional projective variety meets
every hyperplane, $\ov Z$ has dimension at most zero.
Consequently, $Z(\CC)$ is finite.
\end{Rem}

\subsection*{Other fields of characteristic zero}

Let $L$ be a field of characteristic zero. Choose $s,a\in L$ with
$s^2=N$ and $a^2=1+sa$, and let $B:G\times G\longrightarrow L^\times$
be a symmetric bicharacter. Define $K_0$ as before, now as a subfield
of $L$. Theorem~\ref{one} and Proposition~\ref{bound} hold for
$L$-valued solutions, with algebraicity understood over $\QQ$.
Indeed, in the proofs it suffices to replace $\CC$ by an algebraic
closure $\ov L$ of $L$ and $\Qb$ by the algebraic closure of $\QQ$
in $\ov L$. In particular, for any prime $p$ and any $p$-adic field
$L$ with the above data, the values $E(\gzero)$ and $E(-\gzero)$
of a solution $E:G\longrightarrow L^\times$ of \eqref{row} with
$E(0)=a$ are algebraic over $\QQ$.

\subsection{Positive characteristic and a second proof}\label{poschar}

Theorem~\ref{one} and Proposition~\ref{bound} also hold over any
algebraically closed field $\Omega$ of characteristic $\ell>N(3N-4)$.
Choose $s,a\in\Omega$ with $s^2=N$ and $a^2=1+sa$, and take $B$
with values in $\Omega^\times$. Since $\ell\nmid 2N$, we have
$s\ne0$ and $a^2\ne1$. Replace $\QQ$ and $\Qb$ by $\FF_\ell$
and its algebraic closure $k$ in $\Omega$, respectively.
In particular, the attainable pairs belong to $(k^\times)^2$.
The coefficient field $K_0$ is finite, hence perfect. As in the proof of
Proposition~\ref{bound}, it suffices to show that $U$ and $P^2V^N$
are constant on each irreducible component of $Z$ over $k$.

In characteristic $\ell$, the differential relation \eqref{frog8}
alone no longer forces constancy, since $\dlog$ vanishes on
$\ell$-th powers. We therefore use the symmetry of $\F$ before
differentiating. For two points $X,Y$ of $Z$ with values in a common
extension field of $k$, we have, by \eqref{frog6},
\begin{align*}
 Y\trp\F X
 =\sum_{z\in G}Y_z(\F X)(z)
 =\frac{1}{V(X)}
   \sum_{z\in G}w_{\gzero}(z)\frac{Y_z}{X_z}.
\end{align*}
Interchanging $X$ and $Y$ and using the symmetry of $\F$,
we obtain
\begin{equation}\label{twopoints}
 \sum_{z\in G}w_{\gzero}(z)\frac{Y_z}{X_z}
 =\frac{V(X)}{V(Y)}
  \sum_{z\in G}w_{\gzero}(z)\frac{X_z}{Y_z}.
\end{equation}
Differentiating with respect to $Y$ at $Y=X$ gives \eqref{frog8}.

Suppose that one of the functions $U$ and $P^2V^N$, say $H$, is
nonconstant on an irreducible component $Z_0$ of $Z$. Let $C$ be
the closure in $Z_0$ of a closed point of the generic fibre of the
morphism defined by $H$. Since $k(C)$ is a finite extension of
$k(H)$, we have
\begin{align*}
 \operatorname{trdeg}_k k(C)=1.
\end{align*}
Thus $C$ is an irreducible curve on which $H$ is nonconstant.

Since $H$ is nonconstant, it defines a surjective morphism from the
smooth projective model of $C$ to $\PP^1_k$. Choose a zero of
$H$ on this model and let $t$ be a local parameter at this point.
The corresponding embedding $k(C)\hookrightarrow k((t))$ allows us
to write $X=X(t)$ in Laurent series. Put $d_z=\ord_t X_z$,
$\nu=\ord_t V$.
For an indeterminate $T$, the embedding $k((t))\hookrightarrow
k(T)((t))$ given by $t\mapsto Tt$ gives a second point $Y=X(Tt)$
of $Z$. The quotients $X_z(Tt)/X_z(t)$ and $V(t)/V(Tt)$ are units
in $k(T)[[t]]$ with constant terms $T^{d_z}$ and $T^{-\nu}$,
respectively. Taking constant terms in \eqref{twopoints}, we find
\begin{align*}
 \sum_{z\in G}w_{\gzero}(z)T^{d_z}
 =\sum_{z\in G}w_{\gzero}(z)T^{-\nu-d_z}.
\end{align*}
For each exponent $e$, let $m_e$ be the number of occurrences
of $e$ among the exponents $d_z$ minus its number of occurrences
among the exponents $-\nu-d_z$, with $z$ running through
$G\setminus\{0,\gzero\}$. Define $n_e$ similarly, with $z$
running through $\{0,\gzero\}$. Comparing the coefficients
of $T^e$ gives $m_e+n_ea^2=0$ in $k$, with $|m_e|\le N-2$
and $|n_e|\le2$. Multiplying by $m_e+n_ea^{-2}$ and using
$a^2+a^{-2}=N+2$, we obtain
\begin{align*}
 \ell\mid (m_e^2+(N+2)m_en_e+n_e^2).
\end{align*}
Since this integer has absolute value at most $N(3N-4)<\ell$,
it must vanish. If $n_e\ne0$, then $m_e/n_e$ would be a
rational root of $X^2+(N+2)X+1$, which is impossible since
its discriminant $N(N+4)$ is not a square. Thus $m_e=n_e=0$.

Consequently, the multisets of exponents $d_z$ and $-\nu-d_z$
agree separately on $\{0,\gzero\}$ and its complement.
Summing these exponents in $\ZZ$ over $G$ and over
$\{0,\gzero\}$ gives, respectively,
\begin{align*}
 2\sum_{z\in G}d_z=-N\nu,\qquad d_0+d_{\gzero}=-\nu.
\end{align*}
Since $d_0=-\nu$ by \eqref{frog3}, we have $d_{\gzero}=0$.
Thus
\begin{align*}
 \ord_t(P^2V^N)=2\sum_{z\in G}d_z+N\nu=0,\qquad
 \ord_t U=d_{\gzero}=0,
\end{align*}
contrary to our choice of a zero of $H$.

\begin{Rem}
Note that the same argument gives a second proof of Theorem~\ref{one} and
Proposition~\ref{bound} in characteristic zero, since the
irrationality of $a^2$ gives $m_e=n_e=0$ at once.
\end{Rem}

\section{Two examples with a free parameter}

In both examples we take $G=(\Z{2})^2$, $\gzero=(\ov{1},\ov{1})$,
$y=(\ov{0},\ov{1})$ and $a=1\pm\sqrt{2}$. We write the elements of
$G$ in the order $0,\gzero,y,\gzero+y$.

\begin{Exa}\label{two}
Let $B(t,z)=(-1)^{t_1z_1+t_2z_2}$. Here $\gzero=-\gzero$ and
$v_{\szero}=u_{\szero}$. The products $r(0)r(\gzero)=a^2$ and
$r(y)r(\gzero+y)=1$, together with the two exceptional ratios, give
\begin{align*}
 r=(a/u_{\szero},au_{\szero},q,q^{-1})\trp,\qquad
 E=(a,u_{\szero},qc,c),
\end{align*}
where $c=E(\gzero+y)$ is the free initial value on the coset $y+J$
where $J=\laa\gzero\raa=\{0,\gzero\}$. The row becomes
\begin{align}\label{loop3}
 \frac{1}{2}\begin{pmatrix}
  1 & 1 & 1 & 1 \\
  1 & 1 & -1 & -1 \\
  1 & -1 & -1 & 1 \\
  1 & -1 & 1 & -1
 \end{pmatrix}r
 =\begin{pmatrix}
  a\\
  a/u_{\szero}^2\\
  1/(u_{\szero}q)\\
  q/u_{\szero}
 \end{pmatrix}.
\end{align}
Adding and subtracting the first two equations in \eqref{loop3},
respectively, and simplifying, we obtain
\begin{align*}
 (u_{\szero}-1)(u_{\szero}^2+1)=0,\qquad
 q+q^{-1}=a(1-u_{\szero}^{-2}).
\end{align*}
Subtracting the last two equations and factoring gives
$(q^{-1}-q)(1-u_{\szero}^{-1})=0$. If $u_{\szero}^2=-1$, then
$q=\pm1$, contrary to $q+q^{-1}=2a$.
Thus $u_{\szero}=1$ and $q=\pm\ii$. Conversely, substitution shows
that both choices of $q$ work for every $c\in\CC^\times$.
The two ratio vectors are distinguished by $r_{\gzero}(y)=q$.
Thus $\Rg(\CC)$ consists of two points and
$f(\Rg(\CC))=\{(1,1)\}$ is a singleton. Each of the two points gives a
one-dimensional family of functions $E$, parametrized by $c$.
\end{Exa}

In Example~\ref{two}, varying $c$ leaves all the ratios fixed.
We now give an example in which, after omitting the product
equations as in Proposition~\ref{bound}, the function $V$ may vary
even though $U$ remains constant.
For this purpose we keep the same group $G$ and the same
element $\gzero$, but change the bicharacter.

\begin{Exa}\label{vary}
Consider now the bicharacter $B(t,z)=(-1)^{t_1z_2+t_2z_1}$,
which amounts to interchanging the last two rows of the
Fourier matrix in Example~\ref{two}.
For any $b\in\CC^\times$, let $q_1,q_2$ be the roots of
$T^2-a(1-b)T-b$ and put $X=(ab,a,q_1,q_2)\trp$.
Since $q_1+q_2=a(1-b)$, we find that
\begin{align*}
 \F X=(a,ab,-q_2,-q_1)\trp.
\end{align*}
Now $q_1q_2=-b$, so all four coordinates of $X$ are nonzero and
\begin{align*}
 VX_z(\F X)(z)=w_{\gzero}(z)\qquad(z\in G),
 \qquad V=b^{-1}.
\end{align*}
Thus $X\in Z(\CC)$, $U=1$ and $V$ ranges over $\CC^\times$.
In this family $P=-a^2b^2$, so $P^2V^4=a^4$ is indeed constant,
as predicted by \eqref{freeprod} and Lemma~\ref{irrlog}.

Imposing $P=a^2$ leaves precisely $b=\pm\ii$. The products on $J$
and $y+J$ are $a^2b$ and $-b$, respectively. They cannot equal
$a^2$ and $1$ simultaneously. Consequently no member of this
family comes from a solution $E$ of \eqref{row}.

In fact, $\Xg=\emptyset$ for this choice of $B$. Indeed, with
the notation of Example~\ref{two}, the first two equations still give
$u_{\szero}=1$ or $u_{\szero}^2=-1$, whereas subtracting the last two
now gives
\begin{align*}
 (q-q^{-1})(1+u_{\szero}^{-1})=0.
\end{align*}
Since $u_{\szero}\in\{1,\ii,-\ii\}$, we have $1+u_{\szero}^{-1}\ne0$.
Thus $q=\pm1$, contrary to
$q+q^{-1}=a(1-u_{\szero}^{-2})\in\{0,2a\}$.
Thus, in this example, $U$ is constant on a one-dimensional family
in $Z(\CC)$ although the Fourier row at $\gzero$ has no solution.
\end{Exa}

\section[Applications to special values and finite quantum dilogarithms]%
  {Applications to special values\\and finite quantum dilogarithms}

We follow \cite{RW}, version~2. Let $\gamma\in\SL_2(\ZZ)$ be a matrix
of trace $N+2$ with $N\ge1$ and lower row $(c,d)$, where $c>0$.
Let $\tau$ be the quadratic fixed point of $\gamma$ with $\epsilon=c\tau+d>1$.
The group $G=\ZZ^2/\ZZ^2(\gamma-I_2)$ has order $N$.
For row vectors $u,v\in\ZZ^2$, write
$\omega(u,v)=u_1v_2-u_2v_1$. Consider the pairing
\begin{align}\label{loop4}
 B(u,v)=\exp\left(\frac{2\pi\ii}{N}
                  \omega\bigl(u(\gamma-I_2),v\bigr)\right).
\end{align}
Let $M=\gamma-I_2$. Since $\det M=-N$ and
$\operatorname{tr} M=N$, we have
\begin{align}\label{loop5}
 \omega(uM,wM)=-N\omega(u,w),\qquad
 \omega(uM,v)-\omega(vM,u)=N\omega(u,v).
\end{align}
By the first equality in \eqref{loop5}, replacing $v$ by $v+wM$
in \eqref{loop4}, with $w\in\ZZ^2$, changes $\omega(uM,v)$ by an
integer multiple of $N$. Thus $B$ is well defined on $G$ in the
second variable.
The second equality gives the symmetry of $B$, and hence also
its well-definedness on $G$ in the first variable.
Bilinearity of $\omega$ now shows that $B$ induces
a symmetric bicharacter on $G$.

By \cite[(2) and Lemma~2]{RW}, $F_\gamma^+$ and $F_\gamma^-$ are
functions on $G$ which agree off the origin $0\in G$. Take $E=F_\gamma^+$ and
$E^*=F_\gamma^-$. Equation (4) of \cite{RW} gives the values
$a=\sqrt\epsilon$ and $a^{-1}$ at the origin, and their equation (5)
gives nonvanishing. Since $\epsilon+\epsilon^{-1}=N+2$ and
$\epsilon>1$, we have $a-a^{-1}=\sqrt N$. For $N>1$ and
$\gzero\ne0$ we may put $(u,v)=(z,-\gzero)$ in their equation (7)
for every $z\in G$, since this pair is never $(0,0)$.
This gives precisely \eqref{row}.

It follows from Theorem~\ref{one} that both values at $\pm\gzero$ are
algebraic. This proves algebraicity one pair at a time.
For $N=1$ only the origin occurs, and equation (4) of \cite{RW}
suffices.
The Stark--Shintani invariants considered in \cite[p.~3 and
\S\,2.3, Proposition~5]{RW} are of the form $|\alpha|^{-t}$,
where $\alpha=F_\Gamma^+(u)$ for a suitable hyperbolic matrix
$\Gamma\in\SL_2(\ZZ)$ and $t=1$ or $2$.
By the preceding argument, $\alpha$ is algebraic.
Since $|\alpha|^2=\alpha\ov\alpha$ is algebraic,
so is $|\alpha|^{-t}$.

For example, take $\gamma=\M{1}{n}{n}{1+n^2}$ with $n\ge3$.
Then $\ZZ^2(\gamma-I_2)=n\ZZ^2$, so $G\simeq(\Z{n})^2$.
For $\gzero$ of order $n$ we have $\gzero\ne-\gzero$ and $[G:J]=n$.
By Proposition~\ref{dictionary}, rescaling $F_\gamma^+$ on the $n-1$
other cosets gives an $(n-1)$-dimensional family of solutions of
\eqref{row} through $F_\gamma^+$ with all the ratios fixed.
The dimension of these families is unbounded as $n$ increases.

\begin{samepage}
We now consider an arbitrary finite metric group.
Recall from \cite[Definition~1]{RW} that a {\it finite metric
group} is a pair $(G,q)$ consisting of a finite abelian group
$G$ and a function $q:G\longrightarrow\CC^\times$, called
the Gaussian function, satisfying $q(-t)=q(t)$ and such that
\begin{align*}
 B(t,z)=\frac{q(t+z)}{q(t)q(z)}
\end{align*}
is a nondegenerate bicharacter on $G$.
In the notation of \cite{RW}, the value $q(t)$ is denoted by
$\laa t\raa$. In what follows we assume that $N=|G|>1$.
\end{samepage}

A {\it finite quantum dilogarithm} on $(G,q)$ is a function
$E:G\longrightarrow\CC$ satisfying the pentagon relation
\begin{align*}
 B(x,y)E(x)E(y)=C+\frac{1}{s}\sum_{t\in G}
 E(x-t)E(t)q(t)E(y-t)\qquad(x,y\in G)
\end{align*}
for some constant $C\in\CC^\times$, where $s=\sqrt N$
(see \cite[Definition~4 and (31)]{RW}).
When $N\le4$, we also impose the normalization \eqref{origin},
with $a=E(0)$, following \cite[Remark~3]{RW}.

\begin{Cor}[Finite quantum dilogarithms]\label{fqd}
Every finite quantum dilogarithm $E$ on $G$ in the sense of
\cite[Definition~4]{RW}, with the convention of \cite[Remark~3]{RW}
when $N\le4$, satisfies the row \eqref{row} at each nonzero
$\gzero\in G$, with $a=E(0)$.
There are only finitely many such $E$. All their values are algebraic
and, for each $g\ne0$, we have
\begin{align*}
 [K_0(E(g)):K_0]\le 2^{N-1}.
\end{align*}
Here $K_0$ is the same for both choices of $a$, since the other
root of \eqref{origin} is $s-a$.
\end{Cor}
\begin{proof}
By \cite[Theorem~5 and Remark~3]{RW}, $a=E(0)$ satisfies
\eqref{origin} and $E(t)E(-t)=q(t)^{-1}$ for $t\ne0$.
The former identity implies that $E(0)\ne0$, while the latter
implies that $E(t)\ne0$ for every $t\ne0$.
Thus $E$ takes values in $\CC^\times$.
Since $B(t,0)=1$, we have $q(0)=1$, and thus
$1/E^*(t)=q(t)E(-t)$ for every $t\in G$, including $t=0$.

Since $q(-\gzero)=q(\gzero)$, we have
$q(t-\gzero)=q(t)q(\gzero)B(t,-\gzero)$. Thus
\begin{align*}
 (\F r_{\gzero})(z)
  &=\frac{q(\gzero)}{s}\sum_{t\in G}
    E(t)q(t)E(\gzero-t)B(t,z-\gzero)\\
  &=q(\gzero)q(z)E(-z)E(\gzero)E(z-\gzero)\\
  &=\frac{E(z-\gzero)}{E^*(z)E^*(-\gzero)}.
\end{align*}
In the second equality we applied \cite[(36)]{RW} with $x=\gzero$
and $y=z-\gzero$. The term involving $\de_0(x)$ vanishes since
$\gzero\ne0$. Thus every nonzero row holds. Applying
Corollary~\ref{several} for each of the two possible values of $a$,
we find that there are only finitely many such functions $E$ and
that all their values are algebraic. The degree bound follows from
Proposition~\ref{bound}.
\end{proof}

For $N>2$, Long \cite[\S\,4]{Long} uses the eigenspaces of the
Fourier--Weil operator to bound the degree of the extension obtained
by adjoining all the values of $E$ to a suitable coefficient field.

\medskip
\noindent{\bf Non-Archimedean local fields.}
In \cite[\S\,6]{RW}, Radchenko and Wheeler point out how little
is known about solutions of their pentagon equation over
non-Archimedean local fields.
The results of Section~\ref{proof} allow us to study the
algebraicity of these solutions one Fourier row at a time.
They apply to all $p$-adic fields and also to local fields
of sufficiently large positive characteristic.
In fact, we have the following more general result.

Let $L$ be a field of characteristic zero or of characteristic
$\ell>N(3N-4)$, with $s\in L$ such that $s^2=N$ and $q$
taking values in $L^\times$. Define finite quantum
dilogarithms by \cite[(31)]{RW}, with the same convention
for $N\le4$. Then Corollary~\ref{fqd} holds for $L$-valued
solutions, with $K_0$ generated over the prime field by
$s,a$ and the values of $B$. In particular, for a fixed
finite metric group, there are only finitely many such
solutions, all their values are algebraic over the prime
field, and the same degree bound holds.

Indeed, we may pass to an algebraic closure of $L$.
By \cite[Remark~5]{RW}, their Theorem~5 still applies, and
\cite[(36)]{RW} follows from their equation~(33) as before.
The proof of Corollary~\ref{fqd} then carries over by
Section~\ref{proof}.

Thus, over any $p$-adic field, the values of a finite quantum
dilogarithm are algebraic over $\QQ$, with no restriction
on the prime $p$. Over a non-Archimedean local field of
characteristic $\ell>N(3N-4)$, all its values belong to
the finite field of constants.

In particular, in the latter case, extension of scalars
from the field of constants to $L$ gives a bijection between
the corresponding sets of finite quantum dilogarithms.
Indeed, $s^2=N$ and $q(t)^{2N}=1$, the latter because
$q(t)^2=B(t,-t)^{-1}$. Evaluating the pentagon relation
at $x=y=0$ shows that $C$ also belongs to the field of constants.

\end{document}